\documentclass[11pt]{article}
\usepackage[T1]{fontenc}
\usepackage{amsmath,amssymb,amsthm,mathtools,mathrsfs}
\usepackage[sc,noBBpl]{mathpazo}
\usepackage[letterpaper,left=1.04in,right=1.04in,top=.99in,bottom=.93in,
  headheight=15pt,headsep=15pt]{geometry}
\usepackage{microtype,setspace,booktabs,array,enumitem,needspace}
\usepackage{xcolor,fancyhdr,titlesec}
\usepackage[font=small,labelfont=bf,labelsep=period]{caption}
\definecolor{inkblue}{RGB}{29,76,75}
\definecolor{runningink}{RGB}{71,83,81}
\definecolor{hairline}{RGB}{170,185,180}
\usepackage[bookmarksnumbered,colorlinks=true,linkcolor=inkblue,
  citecolor=inkblue,urlcolor=inkblue]{hyperref}
\hypersetup{pdftitle={Nonvanishing of Polynomial Exponential Sums over Finite Fields},pdfauthor={Daqing Wan},pdfsubject={Nonvanishing, exponential sums, and geometric monodromy}}

\setlist{topsep=5pt,itemsep=4pt,parsep=1pt}
\titleformat{\section}[hang]
  {\normalfont\fontsize{18}{21}\selectfont\color{inkblue}}
  {\thesection}{.63em}{}
\titleformat{\subsection}[hang]
  {\normalfont\fontsize{12}{14.5}\selectfont\bfseries}
  {\textcolor{inkblue}{\thesubsection}}{.65em}{}
\titlespacing*{\section}{0pt}{20pt plus 4pt minus 3pt}{8pt plus 2pt}
\titlespacing*{\subsection}{0pt}{14pt plus 3pt minus 2pt}{6pt plus 1pt}
\renewcommand{\sectionmark}[1]{\markboth{\thesection\quad #1}{}}
\fancypagestyle{firstpage}{\fancyhf{}
  \fancyfoot[C]{\small\color{runningink}\thepage}}
\numberwithin{equation}{section}
\newtheoremstyle{spacious}{9pt plus 2pt minus 2pt}{8pt plus 2pt minus 2pt}
  {\itshape}{}{\normalfont\bfseries\color{inkblue}}{.}{.55em}
  {\thmname{#1}\thmnumber{ #2}\thmnote{\normalfont\color{black}\hspace{.33em}(\textit{#3})}}
\theoremstyle{spacious}
\newtheorem{theorem}{Theorem}[section]
\newtheorem{proposition}[theorem]{Proposition}
\newtheorem{lemma}[theorem]{Lemma}
\newtheorem{corollary}[theorem]{Corollary}
\newtheorem{conjecture}{Conjecture}
\theoremstyle{definition}

\newtheorem*{definition*}{Definition}
\newtheorem*{question*}{Question}
\newtheorem{example}[theorem]{Example}
\theoremstyle{remark}

\newcommand{\F}{\mathbb F}
\newcommand{\Q}{\mathbb Q}
\newcommand{\Z}{\mathbb Z}
\newcommand{\C}{\mathbb C}
\newcommand{\A}{\mathbb A}
\newcommand{\Gm}{{\mathbb G_m}}
\newcommand{\Ql}{\overline{\mathbb Q}_{\ell}}
\newcommand{\Tr}{\operatorname{Tr}}

\newcommand{\End}{\operatorname{End}}
\newcommand{\Hom}{\operatorname{Hom}}
\newcommand{\Frob}{\operatorname{Frob}}

\newcommand{\Lc}{\mathcal L}
\newcommand{\V}{\mathcal V}
\newcommand{\T}{\mathcal T}
\newcommand{\B}{\mathcal B}

\title{Nonvanishing of Polynomial\\Exponential Sums over Finite Fields}
\author{Daqing Wan}
\date{December 8, 2026}

\makeatletter
\renewcommand{\maketitle}{%
  \thispagestyle{firstpage}
  {\centering
    {\normalfont\color{inkblue}\fontsize{27}{30}\selectfont
      \@title\par}\vspace{12pt}
    {\normalfont\large\@author\par}}%
  \begingroup
    \renewcommand{\@makefntext}[1]{\noindent ##1}%
    \footnotetext[0]{\@date. The author used ChatGPT for mathematical discussions and assistance with the exposition.}%
  \endgroup
  \vspace{16pt}}
\renewenvironment{abstract}
  {\begingroup\small\noindent\textsc{Abstract.}\enspace\ignorespaces}
  {\par\endgroup}
\newcommand{\manuscriptrunningmark}[1]{\markboth{#1}{}}
\renewcommand*\l@section[2]{\ifnum\c@tocdepth>\z@
  \addpenalty{-\@highpenalty}\vskip 5.3pt plus .6pt
  \begingroup\normalfont
  \let\contentslabelnumber\numberline
  \def\numberline##1{\contentslabelnumber{\color{inkblue}##1}}%
  \@dottedtocline{1}{0pt}{2.2em}{#1}{#2}\endgroup\fi}
\renewcommand{\@dotsep}{6}

\makeatother

\begin{document}
\maketitle

\begin{abstract}
Let $f\in\F_q[X]$ have degree $d\ge2$, where $q=p^a$. The nonvanishing conjecture predicts that the canonical exponential sum $S_q(f)$ is nonzero whenever $\gcd(d,q-1)>1$ and $p$ is sufficiently large in terms of $d$. We prove the conjecture for fixed extension degree with the explicit bound $p>d^{4a}$, by estimating the second moment of the Galois conjugates of $S_q(f)$. For coefficients in $\F_{p^e}$ and $q=p^{en}$, a refinement gives a sufficient bound on $p$ that is polynomial in $n$ for fixed $d,e$. A second method uses the inverse branches of $f$ at infinity. If the geometric monodromy group is doubly transitive or contains a transposition, it gives nonvanishing and bounds on the normalized $p$-adic valuation that are uniform in $a$.
\end{abstract}

\section{Introduction}\label{sec:introduction}
Let $p$ be a prime, let $q=p^a$ with $a\ge1$, and fix a primitive $p$th root of unity $\zeta_p$. For a polynomial $f\in\F_q[X]$ of degree $d\ge2$, write
\[
   \psi_q(y)=\zeta_p^{\Tr_{\F_q/\F_p}(y)},\qquad
   S_q(f)=\sum_{x\in\F_q}\psi_q(f(x)).
\]
If $p\nmid d$, the Weil bound \cite{Wan} gives
\[
                         |S_q(f)|\le (d-1)\sqrt q .
\]
When can $S_q(f)$ vanish? A higher Kloosterman sum illustrates the significance of this question. Its main term can be an explicit multiple of $S_q(f)$, independent of the prescribed norm. For the split algebra $\F_q^3$, if $p\nmid d$ and $b\in\F_q^\times$, the estimate of \cite[Theorem~1.2]{WanKloss} reads
\[
 \sum_{\substack{x,y,z\in\F_q^\times\\xyz=b}}\psi_q\bigl(f(x+y+z)\bigr)
       =(q-2)S_q(f)+E_b,\qquad |E_b|\le(2d+1)q .
\]
There are $(q-1)^2$ summands. If $S_q(f)=0$, the formula gives square-root cancellation for every $b$. For $f(X)=X^2$ in odd characteristic, the quadratic Gauss sum has absolute value $\sqrt q$, so the common main term has size $(q-2)\sqrt q$ and dominates the error as $q$ grows.

The quadratic example suggests asking whether a common factor of $d$ and $q-1$ forces nonvanishing for every polynomial of degree $d$ in sufficiently large characteristic.

\begin{conjecture}[Wan {\cite[Conjecture~1.7]{WanKloss}}]\label{conj:main}
For every $d\ge2$ there is a constant $C(d)$ such that, for every $q=p^a$ and every degree-$d$ polynomial $f\in\F_q[X]$,
\[
       p>C(d),\qquad \gcd(d,q-1)>1
            \quad\Longrightarrow\quad S_q(f)\ne0 .
\]
\end{conjecture}

\Needspace{5\baselineskip}
The monomial already explains the degree condition. Put $h=\gcd(d,q-1)$ and take $A\in\F_q^\times$. Each nonzero $d$th power has exactly $h$ preimages, so
\[
          S_q(AX^d)=1+h\sum_{y\in(\F_q^\times)^d}\psi_q(Ay).
\]
For $h=1$ the sum is zero by additive orthogonality. For $h>1$ it is congruent to $1$ modulo $h\Z[\zeta_p]$, and hence is nonzero. The conjecture asks whether, in large characteristic, this nonvanishing survives every choice of lower-degree terms.

\Needspace{3\baselineskip}
If $f$ permutes $\F_q$, the change of variable $y=f(x)$ gives $S_q(f)=0$. When $q\ge d^4$, every degree-$d$ permutation polynomial over $\F_q$ is exceptional, meaning that it permutes $\F_{q^m}$ for infinitely many $m$ \cite[Theorem~8.4.19]{Zieve}. Lenstra's theorem on the Carlitz--Wan conjecture gives $\gcd(d,q-1)=1$ for such a polynomial \cite{CF}.

Over the prime field, $S_p(f)=0$ if and only if $f$ permutes $\F_p$. To see what changes over an extension, group the summands according to $t=\Tr_{\F_q/\F_p}f(x)$. The minimal polynomial $1+T+\cdots+T^{p-1}$ of $\zeta_p$ gives
\begin{equation}\label{eq:intro:fibres}
 S_q(f)=0\quad\Longleftrightarrow\quad
 \#\{x\in\F_q:\Tr_{\F_q/\F_p}f(x)=t\}=q/p
             \quad\text{for every }t\in\F_p .
\end{equation}
For $q=p$ this says that each value of $f$ occurs exactly once. For $a>1$ it says that each absolute trace occurs equally often. The conjecture predicts that the degree condition prevents this equality in large characteristic.

The characteristic hypothesis is necessary even for $p>d$. Over $\F_7$ the polynomial $X^4+3X$ acts by $x\mapsto4x$ on the nonzero squares and by $x\mapsto2x$ on the nonsquares. Both multipliers are squares, so it permutes $\F_7$, although $\gcd(4,6)=2$.

\subsection{The extension degree and the second moment}

Our first result allows arbitrary coefficients in the summation field.

\begin{theorem}[Fixed extension degree]\label{thm:intro:fixed}
Let $q=p^a$ and let $f\in\F_q[X]$ have degree $d\ge2$. If
\[
                   \gcd(d,q-1)>1,\qquad p>d^{4a},
\]
then $S_q(f)\ne0$.
\end{theorem}

The sums $S_q(uf)$, $u\in\F_p^\times$, are the Galois conjugates of $S_q(f)$, so it suffices to show that their second moment is positive. The degree condition already gives a nonzero sum for the leading monomial of $f$. To relate this monomial to the scalar family $uf$, write $f(X)=\sum_{j=0}^d a_jX^j$. After the change of parameter $u=v^d$ and the substitution $Y=vX$, the phase becomes
\[
             v^d f(Y/v)=a_d Y^d+\sum_{j=0}^{d-1} a_jv^{d-j}Y^j .
\]
At $v=0$ the family therefore has the monomial trace. Section~\ref{sec:prelim} shows how this nonzero boundary value enters the second moment over $\F_p^\times$. The same positive factor occurs in both the main term and the error, which gives the explicit bound in the theorem.

For $f\in\F_{p^e}[X]$ and $q=p^{en}$, Section~\ref{sec:m:quantitative} gives a bound on $p$ polynomial in $n$ for fixed $d,e$, and a nonvanishing criterion using monomial sums at rational critical points.

\subsection{Geometric monodromy and the valuation}

To obtain bounds independent of $a$, we use the inverse branches of $f$ at infinity. Let $G$ be the Galois group of $f(X)-t$ over $\overline{\F}_p(t)$ in its action on the $d$ roots.

\begin{theorem}[Geometric monodromy]\label{thm:intro:monodromy}
Suppose $p>d$ and $p-1>2|G|/d$. If $G$ is doubly transitive or contains a transposition, then $S_q(f)\ne0$.
\end{theorem}

The criterion also covers $\gcd(d,q-1)=1$. A simple critical point, even a nonrational one, gives a transposition if every other point above its value is unramified. The fixed-extension theorem and the doubly transitive case were announced in \cite[Remark~1.8]{WanKloss}. The proof also bounds the valuation, normalized by $v_q(q)=1$.

\begin{corollary}[The valuation of the sum]\label{cor:intro:qslope}
Under the hypotheses of Theorem~\ref{thm:intro:monodromy},
\[
       \frac1d\le v_q(S_q(f))
          \le\frac1d+\frac{|G|}{d^2(p-1)}
          <\frac{3}{2d}.
\]
If $p\equiv1\pmod d$, then $v_q(S_q(f))=1/d$.
\end{corollary}

Order the inverse branches $x_0,\ldots,x_{d-1}$ cyclically at infinity and choose a primitive $d$th root of unity $\zeta$. Under the characteristic bound of Theorem~\ref{thm:intro:monodromy}, Lagrange inversion and the first $p$-adic coefficient give
\[
                 S_q(f)=0\quad\Longrightarrow\quad
                 \sum_{j=0}^{d-1}\zeta^{-pj}x_j=0 .
\]
A transposition interchanges two branches. Subtracting the transformed relation gives a nonzero scalar times the difference of those branches. Double transitivity rules out the relation by irreducibility of the augmentation representation. Section~\ref{sec:u:coefficients} derives the relation. Section~\ref{sec:u:double-transitivity} proves the monodromy and valuation bounds and concludes with an exact valuation for $AX^d+BX$.

Both main theorems apply to every nontrivial additive character of $\F_q$. Indeed, each such character has the form $y\mapsto\psi_q(Ay)$ for some $A\in\F_q^\times$, and scaling $f$ by $A$ preserves its degree and geometric monodromy group.

\par\medskip
\begingroup
\setlength{\parskip}{0pt}
\tableofcontents
\sectionmark{Introduction}
\endgroup
\clearpage

\section{The second moment for fixed extension degree}\label{sec:prelim}\label{sec:c:applications}

We prove Theorem~\ref{thm:intro:fixed} by comparing a family of sums with its specialization to the leading monomial. Throughout this section the
summation field is $\F_q$, with $q=p^a$, and the coefficients of $f$
are arbitrary in $\F_q$. The average over scalar multiples below involves only the $p-1$ Galois conjugates.

\subsection{What a zero sum would imply}

\begin{lemma}[Trace fibres]\label{lem:pre:balance}
Write $n_t=\#\{x\in\F_q:\Tr_{\F_q/\F_p}f(x)=t\}$ for $t\in\F_p$.
Then $S_q(f)=0$ if and only if all $n_t=q/p$. Moreover, the $S_q(uf)$
for $u\in\F_p^*$ are the cyclotomic conjugates of $S_q(f)$.
\end{lemma}
\begin{proof}
The polynomial $\sum_{t=0}^{p-1}n_t T^t$ vanishes at $\zeta_p$ precisely
when it is a multiple of $1+T+\cdots+T^{p-1}$. Its coefficients sum
to $q$. Replacing $\zeta_p$ by $\zeta_p^u$ gives the second assertion.
\end{proof}

\begin{lemma}[Polynomial symmetries]\label{lem:pre:orbits}
Let $h>1$ divide $q-1$. If $f(X)=g(X^h)$ for some $g\in\F_q[X]$, then
\[
 S_q(f)\equiv\psi_q(f(0))\pmod{h\Z[\zeta_p]},\qquad S_q(f)\ne0 .
\]
In particular this holds for an even polynomial in odd characteristic
and for $AX^d$ when $A\ne0$ and $\gcd(d,q-1)>1$.
\end{lemma}
\begin{proof}
Writing $f(X)=g(X^h)$ is equivalent to the identity $f(\xi X)=f(X)$ for every $\xi^h=1$. For
the converse, take $\xi$ primitive of order $h$ and compare coefficients of $X^j$. A nonzero
coefficient forces $\xi^j=1$, hence $h\mid j$. The $h$th roots of unity act freely on
$\F_q^\times$ by multiplication, and the summand is constant on each orbit. These orbits
contribute multiples of $h$ in $\Z[\zeta_p]$. The term at $x=0$ is a root of unity, so its
residue modulo $h$ is a unit.
\end{proof}

\begin{lemma}[Quadratic sums]\label{lem:pre:quadratic}
For odd $p$, let $\chi$ be the quadratic character of $\F_q^*$.
Its quadratic Gauss sum for the canonical additive character $\psi_q$ is
\[
                      G_q=\sum_{y\in\F_q^*}\chi(y)\psi_q(y).
\]
If $A\ne0$, then
\[
 S_q(AX^2+BX+C)=\psi_q(C-B^2/(4A))\chi(A)G_q,
 \qquad G_q^2=\chi(-1)q.
\]
Consequently this sum is a unit at every prime away from $p$.
\end{lemma}
\begin{proof}
Extend $\chi$ by $\chi(0)=0$. Each $y\in\F_q$ has $1+\chi(y)$
square roots, so additive orthogonality gives
\[
 \sum_{x\in\F_q}\psi_q(Ax^2)
   =\sum_{y\in\F_q}(1+\chi(y))\psi_q(Ay)=\chi(A)G_q .
\]
Completing the square gives the formula for $S_q$. In
$G_q\overline{G_q}$ substitute $x=ty$ in the double sum. The sum over
$y\ne0$ is $q-1$ for $t=1$ and $-1$ otherwise. Since
$\sum_{t\ne0}\chi(t)=0$, this gives $G_q\overline{G_q}=q$.
The substitution $y\mapsto-y$ gives $\overline{G_q}=\chi(-1)G_q$.
The unit assertion follows from $G_q^2=\chi(-1)q$, since the other
factors are roots of unity.
\end{proof}

\begin{definition*}[Second moment of the Galois conjugates]
For $u\in\F_p^\times$, let $\sigma_u$ be the automorphism of $\Q(\zeta_p)$ taking $\zeta_p$ to
$\zeta_p^u$. The second moment of $S_q(f)$ over its Galois conjugates is
\[
 M=\sum_{u\in\F_p^\times}\bigl|\sigma_u(S_q(f))\bigr|^2
  =\sum_{u\in\F_p^\times}|S_q(uf)|^2 .
\]
Each automorphism occurs once, including when different automorphisms give the same value.
\end{definition*}
By Lemma~\ref{lem:pre:balance}, $S_q(f)\ne0$ is equivalent to $M>0$.
This moment has an elementary interpretation. Expand the squares and
sum over all $u\in\F_p$, including zero. Additive orthogonality
counts pairs with equal traces, giving $M+q^2=p\sum_b n_b^2$ and hence
\[
                  M/p=\sum_{b\in\F_p}(n_b-q/p)^2 .
\]
Thus it suffices to detect a deviation from the average trace-fibre size.

\subsection{Varying the scalar in the exponential sum}\label{sec:c:scalar}

Let $k$ be a finite field over which $f$ is defined. Fix a prime $\ell\ne p$, an embedding
$\Ql\hookrightarrow\C$, and the Artin--Schreier sheaf $\Lc_\psi$ for the chosen character of
$\F_p$. We use geometric Frobenius. The variable $X$ is the variable of summation. The
multiplier $u$ of $f(X)$ varies on $\Gm_k=\A^1_k\setminus\{0\}$. Taking compactly supported
cohomology along the projection $(X,u)\mapsto u$ gives the sheaf $\V_f$ with geometric fibre
\begin{equation}\label{eq:c:scalar}
       (\V_f)_u=H_c^1(\A^1_{\overline\F_p},\Lc_{\psi(uf(X))}) .
\end{equation}
Over an extension $\F_q$ of $k$, every $u\in\F_q^\times$ gives such a fibre with its
$q$-Frobenius action. In the second moment we use only the $p-1$ values $u\in\F_p^\times$,
which index the Galois conjugates of $S_q(f)$.

\begin{proposition}\label{prop:c:scalar}
Suppose $p>d$ and let $A$ be the leading coefficient of $f$. The sheaf $\V_f$ is lisse of rank
$d-1$ and pure of weight one on $\Gm_k$. At $u\in\F_q^\times$ its $q$-Frobenius trace is
$-S_q(uf)$. It is tame at $u=0$, and its pullback by $u=v^d$ extends lisse across $v=0$ with
fibre
$H_c^1(\A^1_{\overline\F_p},\Lc_{\psi(AY^d)})$, with its Frobenius action over $k$. At
$u=\infty$ the only possible breaks are $0$ and $1$.
\end{proposition}

\begin{proof}
\emph{The fibres and the parameter value $u=0$.}
Write $f(X)=\sum_{i=0}^d a_iX^i$, with $a_d=A$. After the change $u=v^d$, put
\[
 P_v(Y)=\sum_{i=0}^d a_i v^{d-i}Y^i,\qquad
 P_v(vX)=v^df(X),\qquad P_0(Y)=AY^d .
\]
For every fixed $v$, including $v=0$, the polynomial $P_v$ has degree $d$ in $Y$. At
$Y=\infty$ it has a pole of order $d$ prime to $p$. The rank-one Artin--Schreier sheaf
$\Lc_{\psi(P_v)}$ therefore has Swan conductor $d$ there, and wild inertia fixes no nonzero
vector. The Grothendieck--Ogg--Shafarevich formula on the $Y$-line gives $\chi_c=1-d$. Both
$H_c^0$ and $H_c^2$ vanish, so $\dim H_c^1=d-1$. At $Y=\infty$ the wild inertia group has zero
invariants on the stalk and has $\ell$-cohomological dimension zero. It follows that the local
inertia cohomology vanishes. Thus $H_c^1=H^1$, and the weight bounds and duality give purity
of weight one.

The conductor just computed is constant as $v$ varies. The constant-conductor theorem
therefore makes these degree-one cohomology groups a lisse sheaf on the whole $v$-line
\cite[Theorem 2.1.1 and Corollary 2.1.2]{LaumonSwan}, \cite[Lemma 6.4(1)]{Katz}. For $v\ne0$,
the substitution $Y=vX$ identifies it with the pullback of $\V_f$. Its fibre at $v=0$ is the
cohomology for $AY^d$ over the original field $k$, so the identification includes Frobenius.
Since $v\mapsto v^d$ is finite \'etale over $u\ne0$ and tamely ramified above $u=0$, this
proves lissity on $\Gm_k$ and tameness at $u=0$. The trace formula on the $X$-line gives the
sign in $\Tr(\Frob_{q,u}\mid\V_f)=-S_q(uf)$, since only $H_c^1$ occurs.

\smallskip\noindent\emph{The breaks at $u=\infty$.}
Work over $\overline\F_p$, since breaks are geometric. Introduce the value coordinate $t=f(X)$
and put $\mathcal F=f_*\Ql$ on the $t$-line. Away from the branch values its geometric fibre
is the permutation representation on the $d$ roots of $f(X)=t$. Its monodromy embeds in $S_d$.
As $p>d$, the order of $S_d$ is prime to $p$, so wild inertia acts trivially on $\mathcal F$
at every branch value and at $t=\infty$.

The finite map $X\mapsto t$ and the projection formula give, for $u\ne0$,
\[
 (\V_f)_u
   \simeq H_c^1(\A^1_t,\mathcal F\otimes\Lc_{\psi(ut)}) .
\]
This identifies $\V_f$ on $u\ne0$ with the Fourier transform of $\mathcal F$, with the usual
cohomological shift. Laumon's stationary-phase formula decomposes the inertia representation
at $u=\infty$ into local contributions from the $t$-line. The local transform from $t=\infty$
to $u=\infty$ vanishes for tame input. The remaining contributions come from the finite
critical values $b=f(c)$, where $f'(c)=0$ \cite[Proposition 2.3.3.1 and Theorem
2.4.3]{LaumonFT}.

At such a value write $t=b+s$. Then
\[
 \Lc_{\psi(ut)}=\Lc_{\psi(bu)}\otimes\Lc_{\psi(us)} .
\]
The first factor is independent of $s$ and comes outside the local Fourier transform. In the
centered coordinate $s$, the ramified characters of $\mathcal F$ are tame Kummer characters.
Their local Fourier transforms are tame as well \cite[Proposition 2.5.3.1]{LaumonFT}. Thus the
contribution of $b$ is a tame representation tensored with $\Lc_{\psi(bu)}$. For $b=0$ it has
break $0$. For $b\ne0$, the function $bu$ has a simple pole at $u=\infty$, so its
Artin--Schreier character has break $1$. Tensoring with a tame representation leaves this wild
inertia action unchanged. This proves the asserted bound for every critical value.
\end{proof}

\subsection{Detecting an arithmetic character}\label{sec:c:orthogonality}

Fix a geometric generic point $\bar\eta$ of $\Gm$ and write
$G=\pi_1(\Gm_{\overline\F_p},\bar\eta)$. The geometric and arithmetic fundamental groups fit
into the exact sequence
\[
  1\longrightarrow G\longrightarrow\pi_1(\Gm/\F_p)
    \longrightarrow\operatorname{Gal}(\overline{\F}_p/\F_p)
    \longrightarrow 1 .
\]
Choose a lift $F$ of geometric Frobenius. All lifts form the coset
$GF=\{hF:h\in G\}$, and each $u\in\F_p^*$ determines a Frobenius
conjugacy class in this coset. The following estimate relates traces on
the whole coset to the traces at these $p-1$ rational points.

\Needspace{8\baselineskip}
\begin{proposition}[Effective orthogonality]\label{prop:c:detection}\label{lem:c:gram}
Let $\mathcal H$ be a lisse sheaf on $\Gm/\F_p$ of rank $R$, pure of weight $w$, tame at zero
and with breaks at most one at infinity. Write $H=\mathcal H_{\bar\eta}$ for its geometric
generic fibre. For any sheaf, a superscript $G$ denotes the geometric invariants in this
fibre. Put
\[
    \mathcal E=\mathcal H\otimes\mathcal H^\vee,\qquad
    \Gamma=\Tr(F\mid\mathcal E^G).
\]
Then $\Gamma\ge0$, and $\Gamma>0$ if and only if
$\Tr(g\mid\mathcal H)\ne0$ for some $g\in GF$. Moreover,
\begin{equation}\label{eq:c:detectioninequality}
 \left|p^{-w}\sum_{u\in\F_p^*}|\Tr(\Frob_{p,u}\mid\mathcal H)|^2
                -p\Gamma\right|
     \le R^2\sqrt p\,\Gamma .
\end{equation}

For the sharper form, let $D$ be the sum of the squared ranks of the distinct irreducible geometric constituents with nonzero coefficient in the trace on $GF$ (see \eqref{eq:c:decomposition}). Then the same moment, centered at $(p-1)\Gamma$, has error at most $(D-1)\sqrt p\,\Gamma$. If $\Gamma=0$, every trace on the coset vanishes.

\end{proposition}

The factor $\Gamma$ on the right of \eqref{eq:c:detectioninequality}
is essential for Theorem~\ref{thm:intro:fixed}. The boundary calculation
will give $\Gamma>0$, but it can be as small as $1/p$, even for $f=X^3$
(see page~\pageref{ex:c:smallgamma}). Since the main term and the
error bound both contain $\Gamma$, the moment is positive as soon as
$p>R^4$, however small $\Gamma$ may be.

\begin{proof}
\emph{The trace formula for the moment.}
Write $F_u=\Frob_{p,u}$, and take compactly supported cohomology on
$\Gm_{\overline{\F}_p}$. The dual $\mathcal H^\vee$ is pure of weight $-w$, so $\mathcal E$ is
pure of weight zero. Its Frobenius eigenvalues are ratios of eigenvalues of $\mathcal H$ and
have complex absolute value one. More explicitly, purity gives
$\alpha^{-1}=p^{-w}\overline\alpha$ for each eigenvalue $\alpha$ of
$F_u$ on $\mathcal H_u$. The trace on $\mathcal E_u$ is the product of
the traces on $\mathcal H_u$ and its dual. Hence the precise relation
between the moment in \eqref{eq:c:detectioninequality} and the trace
formula is
\[
 \begin{aligned}
  p^{-w}\sum_{u\in\F_p^*}|\Tr(F_u\mid\mathcal H_u)|^2
   &=\sum_{u\in\F_p^*}\Tr(F_u\mid\mathcal E_u)\\
   &=p\Gamma-\Tr(F\mid H_c^1(\mathcal E)).
 \end{aligned}
\]
Indeed $H_c^0=0$. By duality $H_c^2(\mathcal E)=\mathcal E_G(-1)$,
where the subscript denotes geometric coinvariants. Geometric
semisimplicity identifies them with $\mathcal E^G$, and the Tate twist
$(-1)$ multiplies the Frobenius trace by $p$
\cite[Theorem 3.4.1(iii)]{Deligne}.

One already gets an absolute error bound from this identity. If
$h=\dim\mathcal E^G$, the Grothendieck--Ogg--Shafarevich formula on
$\Gm$ gives
\[
  \dim H_c^1(\mathcal E)=h+\operatorname{Swan}_\infty(\mathcal E)
       \le h+(R^2-h)=R^2 .
\]
Here the invariant subspace has break zero, the other breaks are at
most one, and the sheaf is tame at zero. Deligne's weight bound gives
$|\Tr(F\mid H_c^1(\mathcal E))|\le R^2\sqrt p$
\cite[Corollary 3.3.4]{Deligne}. To retain the factor $\Gamma$ we apply
the same calculation to pairs of irreducible constituents before
summing their traces.

\smallskip\noindent\emph{The traces that occur.}
By geometric semisimplicity we can write the $\Ql$-representation of $G$ on $H$ as
\[
 H|_G\simeq\bigoplus_i V_i^{\oplus m_i}
       \simeq\bigoplus_i V_i\otimes M_i,\qquad
 M_i=\Hom_G(V_i,H),\quad \dim M_i=m_i .
\]
There is one index $i$ for each isomorphism class of irreducible constituents. The map
$v\otimes m\mapsto m(v)$ identifies $V_i\otimes M_i$ with the sum of all copies of $V_i$ in
$H$, its \emph{isotypic subspace}. Once a direct sum decomposition into $m_i$ copies has been
chosen, their inclusions form a basis of $M_i$.

The identification $H\otimes H^\vee\simeq\End(H)$ sends $v\otimes\lambda$ to the $\Ql$-linear
map $x\mapsto\lambda(x)v$ from $H$ to itself. Under this identification $h\in G$ acts on an
endomorphism $A$ by $A\mapsto hAh^{-1}$. Hence the geometric invariants consist precisely of
the linear maps $A:H\to H$ satisfying $A(hx)=hA(x)$ for all $h\in G$ and $x\in H$. In blocks,
Schur's lemma gives
\[
 (H\otimes H^\vee)^G=\End_G(H)
   \simeq\bigoplus_{i,j}\Hom_G(V_i,V_j)\otimes\Hom(M_i,M_j)
   \simeq\bigoplus_i\End(M_i).
\]
Indeed $\Hom_G(V_i,V_j)=0$ for $i\ne j$, and $\End_G(V_i)$ consists of scalars.

To see how Frobenius acts on these blocks, use normality of $G$. For $v$ in a copy $V$ of $V_i$ and $h\in G$ we have
\[
 h(Fv)=F\bigl((F^{-1}hF)v\bigr),\qquad F^{-1}hF\in G .
\]
Thus $FV$ is another irreducible $G$-subspace. Its type depends only on that of $V$, since
conjugation by $F$ carries an isomorphism between two copies to an isomorphism between their
images. Applying the same argument to $F^{-1}$ shows that $F$ permutes the isotypic subspaces.
Conjugation $A\mapsto FAF^{-1}$ induces the same permutation on their endomorphism blocks
$\End(M_i)$. On an orbit of length greater than one every diagonal block is zero, both for
this conjugation action and for $hF$ on $H$. Only Frobenius-fixed types can therefore
contribute to either trace.

For a fixed type we may choose a copy $\B_i$ of $V_i$ inside $H$ stable
under the chosen Frobenius lift $F$. To see this, let $\rho_i$ denote the
$G$-action on $V_i$. The representation $h\mapsto\rho_i(FhF^{-1})$ is isomorphic to $\rho_i$,
so an invertible linear map $A_i$ on $V_i$ satisfies
\[
 A_i\rho_i(h)=\rho_i(FhF^{-1})A_i\qquad(h\in G).
\]
For $m\in M_i$, this identity shows that $FmA_i^{-1}:V_i\to H$ is again $G$-equivariant. Thus
$m\mapsto FmA_i^{-1}$ is an automorphism of $M_i$. Choose an eigenvector
$m\ne0$, with eigenvalue $\lambda$. Then $Fm=m(\lambda A_i)$:
the image of $m$ is a copy of $V_i$ stable under both $G$ and $F$.
Their density in the arithmetic fundamental group gives the required
arithmetic subsheaf.
Identify $V_i$ with this copy $\B_i$. On the isotypic summand, Frobenius acts by
\[
 F\bigm|_{\B_i\otimes M_i}=(F|_{\B_i})\otimes F_i,
 \qquad F_i(m)=F\circ m\circ(F|_{\B_i})^{-1}.
\]
At $u\in\F_p^\times$ the first factor has trace $\Tr(F_u\mid\B_{i,\bar u})$, which can vary with $u$. The second factor is the same $F_i$ at every $u$, since $G$ acts trivially on $M_i$. Purity gives absolute value $p^{w/2}$ for the eigenvalues of $F_u$ on both $\B_i$ and the full summand, so every eigenvalue of $F_i$ has absolute value one.

Write $c_i=\Tr(F_i\mid M_i)$, where $M_i=\Hom_G(\B_i,H)$ is the multiplicity space. Frobenius on $\End(M_i)$ has trace $\Tr(F_i\mid M_i)\Tr(F_i^{-1}\mid M_i)=|c_i|^2$. Hence
\begin{equation}\label{eq:c:decomposition}
  \Gamma=\sum_i|c_i|^2,\qquad
  \Tr(g\mid H)=\sum_i c_i\Tr(g\mid\B_i)\quad(g\in GF),
\end{equation}
where henceforth the indices run over the fixed types. The traces on
the right are linearly independent as functions on $GF$. Here is a
short verification. The span of the tuples $(\rho_i(h))_i$, $h\in G$,
is the full product $\prod_i\End(V_i)$. Indeed, put a basis of each
$V_i$ into the corresponding coordinates of
$\bigoplus_i V_i^{\oplus\dim V_i}$. The translates of this one vector
span the direct sum: otherwise there is a nonzero $G$-map to some $V_j$
killing their span. By Schur's lemma its value on the chosen vector
would be a nontrivial linear relation among the basis vectors of $V_j$.
Thus a linear combination of the tuples can prescribe arbitrary images
of all these basis vectors at once. A relation among the traces at
$g=hF$ can now be tested on a tuple with $(F|_{\B_j})^{-1}$ in the
$j$th factor and zero elsewhere. Its $j$th coefficient times $\dim V_j$
is zero. This proves independence, and hence the asserted equivalence
between $\Gamma>0$ and a nonzero trace on $GF$.

\smallskip\noindent\emph{The relative error.}
Put $r_i=\dim V_i$ and $t_i(u)=p^{-w/2}\Tr(F_u\mid\B_i)$. The trace of $\B_i\otimes\B_j^\vee$ at $u$ is $t_i(u)\overline{t_j(u)}$. When $i=j$, the trace map splits off the scalar endomorphisms by the projection $A\mapsto(\Tr A/r_i)1$.
\[
  \End(\B_i)=\Ql\cdot 1\ \oplus\
            \ker\bigl(\Tr:\End(\B_i)\longrightarrow\Ql\bigr).
\]
The scalar line contributes $p-1$, one for each $u\in\F_p^\times$. The trace-zero part has no geometric invariants by Schur's lemma and no coinvariants by semisimplicity. The same vanishing holds for the entire tensor product if $i\ne j$. In either case the remaining sheaf has rank $r_ir_j-\delta_{ij}$, where $\delta_{ij}$ is the Kronecker delta. Its $H_c^0$ and $H_c^2$ vanish. As it is tame at zero with breaks at most one at infinity, Grothendieck--Ogg--Shafarevich bounds $\dim H_c^1$ by $r_ir_j-\delta_{ij}$. The trace formula and Deligne's weight bound now give
\begin{equation}\label{eq:c:grammatrix}
 \left|\sum_{u\in\F_p^\times}t_i(u)\overline{t_j(u)}
                -(p-1)\delta_{ij}\right|
         \le (r_ir_j-\delta_{ij})\sqrt p .
\end{equation}
Multiply by $c_i\overline{c_j}$ before summing the pairings. By \eqref{eq:c:decomposition} the diagonal main terms sum to $(p-1)\Gamma$. By the triangle inequality, the absolute error is at most
\[
  \sqrt p\left[\left(\sum_{c_i\ne0}r_i|c_i|\right)^2-\sum_i|c_i|^2\right]
     \le (D-1)\sqrt p\,\Gamma,\qquad
   D=\sum_{c_i\ne0}r_i^2 ,
\]
where the last inequality is Cauchy--Schwarz. Thus
\begin{equation}\label{eq:c:activebound}
 \left|p^{-w}\sum_{u\in\F_p^\times}|\Tr(F_u\mid\mathcal H_u)|^2
                -(p-1)\Gamma\right|
       \le (D-1)\sqrt p\,\Gamma .
\end{equation}
If all $c_i$ vanish, both sides are zero. Otherwise $1\le D\le R^2$, since each contributing geometric type enters once and their ranks sum to at most $R$. Shifting the center by $\Gamma$ recovers \eqref{eq:c:detectioninequality}.

\end{proof}

\Needspace{8\baselineskip}
\subsection{Tensor induction from the summation field}

\begin{proof}[Proof of Theorem~\ref{thm:intro:fixed}]
Form $\V_f$ over $\F_q$ and take its tensor induction $\T$ to
$\F_p$. After base change to $\F_q$ it is the tensor product of the
$a$ conjugates of $\V_f$, so it is pure of weight $a$ and has rank
$R=(d-1)^a$. It is tame at zero, and every upper inertia group of
index greater than one at infinity acts trivially on every factor,
hence also on the tensor product.

An element $g$ of the degree-one coset permutes the factors cyclically
\cite[Propositions 1.1--1.2]{FW}. Choose a basis on the first factor
and transport it by $g$ to each successive factor. The return map
on the first factor is $g^a$. In the tensor-product trace, a diagonal
term can occur only if all its basis indices agree. Summing over that
common index gives
\begin{equation}\label{eq:c:ordinaryinduction}
    \Tr(g\mid\T)=\Tr(g^a\mid\V_f).
\end{equation}
At $u\in\F_p^*$ the right side is $-S_q(uf)$. It remains to show
that the character on the degree-one coset is nonzero somewhere.

Let $A$ be the leading coefficient of $f$. After pullback by $u=v^d$,
Proposition~\ref{prop:c:scalar} extends the family across $v=0$.
Tensor induction commutes with this pullback, since both operations
tensor the same conjugate factors with the same cyclic action after
base change. Thus the trace at zero of the extended tensor induction is
$-S_q(AX^d)$ by \eqref{eq:c:ordinaryinduction}. This number is nonzero
by Lemma~\ref{lem:pre:orbits} since $\gcd(d,q-1)>1$.
The map from the arithmetic fundamental group of the punctured
$v$-line to that of the whole line is surjective and preserves degrees.
The Frobenius at zero therefore has a degree-one lift on the punctured
line. Its image on the $u$-line gives the required nonzero character
value.

The trace at the boundary point $v=0$ now gives $\Gamma>0$ by
Proposition~\ref{prop:c:detection}. For $\mathcal H=\T$ the weight is
$a$, so $p^a=q$, and \eqref{eq:c:detectioninequality} reads
\[
  \left|\frac{M}{q}-p\Gamma\right|\le R^2\sqrt p\,\Gamma ,
  \qquad R=(d-1)^a .
\]
In particular,
\[
    \frac{M}{q}\ge\sqrt p\,(\sqrt p-R^2)\Gamma>0
                  \qquad\text{if }p>R^4=(d-1)^{4a}.
\]
The stated condition $p>d^{4a}$ implies both $p>d$ and $p>R^4$. We have therefore obtained
$M>0$. By Lemma~\ref{lem:pre:balance}, one nonzero Galois conjugate implies $S_q(f)\ne0$.
\end{proof}

\subsection{Fixed constituents and the size of \texorpdfstring{$\Gamma$}{Gamma}}

The trace $\Gamma=\Tr(F\mid\End_G(H))$ in Proposition~\ref{prop:c:detection} can be
nonintegral even for a sheaf pulled back from $\operatorname{Spec}\F_p$. For example, take
rank two and give Frobenius characteristic polynomial $T^2-T+p$. The companion matrix belongs
to $\mathrm{GL}_2(\Z_\ell)$ for $\ell\ne p$, so it defines such a sheaf. The roots
$\alpha,\beta$ are complex conjugates of modulus $\sqrt p$, giving weight one. Here $G$ acts
trivially, and
\[
 \Gamma=(\alpha+\beta)(\alpha^{-1}+\beta^{-1})
       =\frac{(\alpha+\beta)^2}{\alpha\beta}=\frac1p .
\]
Thus even when $\mathcal H\otimes\mathcal H^\vee$ is pure of weight zero, Frobenius can act on
the geometric invariants with a small positive trace.

Assume now $p>d$. For the scalar family $\V_f$ over $\F_q$, the trace
$\Gamma(\V_f)=\Tr(\Frob_q\mid\End_G(\V_f))$ is an integer.
Indeed, the cover $u=v^d$ in Proposition~\ref{prop:c:scalar}
identifies the action of tame inertia at zero with the action of
$Y\mapsto\xi Y$, $\xi\in\mu_d$, on the cohomology of $AY^d$.
Under $Y\mapsto t=Y^d$, the eigenspace for each nontrivial character
$\chi$ of $\mu_d$ is the degree-one compactly supported cohomology of
$\Lc_\chi\otimes\Lc_{\psi(At)}$ on $\Gm$, where $\Lc_\chi$ is the
corresponding Kummer sheaf. This eigenspace has dimension one: the
sheaf is tame at zero, has Swan conductor one at infinity, and has
zero $H_c^0$ and $H_c^2$. These $d-1$ lines account for the entire
rank. Thus no geometric irreducible constituent of $\V_f$ can occur
twice. Frobenius permutes the corresponding scalar endomorphism lines
by permuting their identity maps, so $\Gamma(\V_f)$ counts the
Frobenius-fixed constituents. Choose a Frobenius lift at zero.
If $\gcd(d,q-1)>1$, some nontrivial
inertia character satisfies $\chi^q=\chi$. The unique constituent
containing its eigenline is fixed, giving $\Gamma(\V_f)\ge1$.

\smallskip\noindent\emph{Which ranks enter the second moment?}
The original family $\V_f$ has rank $d-1$ and its tensor induction
$\T$ has rank $(d-1)^a$. One can often bound the error for $\T$
using much smaller ranks on $\V_f$. Decompose the geometric fibre of
$\V_f$ as a direct sum of $G$-stable subspaces permuted by
$q$-Frobenius, and let $b_j$ be the ranks of the subspaces
\emph{fixed} by that permutation. For example, one can take the
inequivalent irreducible constituents just described. A coarser
decomposition is equally valid if its subspaces are permuted by
Frobenius. For the types of $\T$ in \eqref{eq:c:decomposition} one has
\begin{equation}\label{eq:c:blockbound}
 \sum_{c_i\ne0}r_i\ \le\ \sum_j b_j^a,\qquad
 D=\sum_{c_i\ne0} r_i^2\ \le\ \sum_j b_j^{2a}.
\end{equation}

To see this, let $g\in GF$. Then $g^a$ acts on these subspaces by the
same permutation as $q$-Frobenius. A moved subspace contributes zero
to its trace. Each fixed subspace $U_j$ is an arithmetic subsheaf
over $\F_q$, since it is stable under $G$ and a lift of $q$-Frobenius.
By \eqref{eq:c:ordinaryinduction}, its trace at $g^a$ is the trace
at $g$ of its own tensor induction, of rank $b_j^a$. Thus, on the
whole coset $GF$, the trace of $\T$ is the sum of the traces of these
tensor inductions.

Every type with $c_i\ne0$ must therefore occur in at least one of
them. Indeed, apply the linear independence of the traces in
\eqref{eq:c:decomposition} to the direct sum of $\T$ and the tensor
inductions of the $U_j$. For each geometric type use the same
arithmetic representative throughout: any two choices of its
Frobenius action differ by a scalar, by Schur's lemma. Comparing the
coefficients of that type in the trace identity proves the assertion.
Assign each contributing type to one tensor induction in which it
occurs. The ranks assigned to $U_j$ sum to at most $b_j^a$, so their
squares sum to at most $b_j^{2a}$. Summing proves
\eqref{eq:c:blockbound}.

In particular, when $p>d$ and $\gcd(d,q-1)>1$, the argument of
Theorem~\ref{thm:intro:fixed} gives $S_q(f)\ne0$ as soon as $p>D^2$.
For a geometrically reducible $\V_f$, the ranks of all its irreducible
constituents partition $d-1$ into at least two positive parts.
The sum of their $2a$th powers is largest for the parts $d-2$ and $1$:
merging two parts increases the sum, and moving one unit from the
smaller of two parts to the larger increases it as long as the smaller
part exceeds one. Hence $D\le(d-2)^{2a}+1$ in this case.
When $a=1$ and $\V_f$ is geometrically irreducible, there is a single
type of rank $R=d-1$ with multiplicity one, so $D=R^2$.

\Needspace{7\baselineskip}
\phantomsection\label{ex:c:smallgamma}
\smallskip\noindent\emph{A small positive value of $\Gamma$.}
The trace on the multiplicity spaces of $\T$ explains why the integer
lower bound for $\Gamma(\V_f)$ need not survive tensor induction.
Take $p=4219$, $q=p^3$ and $f=X^3$. After $u=v^3$ the substitution
$Y=vX$ makes the scalar family constant. Hence $\T$ also becomes
geometrically constant on this tame cover. The quotient of $\End(\T)$
by its geometric invariants has zero compactly supported cohomology:
$H_c^0$ and $H_c^2$ vanish, and tameness at both ends gives $H_c^1=0$
by Grothendieck--Ogg--Shafarevich. The invariants contribute
$\Gamma(\T)$ at each nonzero prime-field scalar, so the trace formula
here is exact:
\[
 \Gamma(\T)=\frac{1}{(p-1)q}\sum_{u\in\F_p^*}|S_q(uX^3)|^2
           =\frac{|S_q(X^3)|^2}{q}.
\]
The second equality follows because $3\mid p^2+p+1$, so every
$u\in\F_p^*$ is a cube in $\F_{p^3}$.

To evaluate the last sum, let $\chi$ be a cubic character of $\F_p^*$,
extended by zero, and write
\[
 G(\chi)=\sum_{t\in\F_p^*}\chi(t)\psi_p(t),\qquad
 J=\sum_{t\in\F_p}\chi(t)\chi(1-t).
\]
The two cubic characters of $\F_{p^3}^*$ are the norm lifts of
$\chi$ and $\bar\chi$. Counting cube roots gives the sum of their Gauss
sums. The Hasse--Davenport lifting formula in degree three, followed
by the identity $G(\chi)^3=pJ$, yields
\[
       S_{p^3}(X^3)=G(\chi)^3+G(\bar\chi)^3=p(J+\bar J).
\]
Indeed $G(\chi)^2=J G(\bar\chi)$ and $G(\chi)G(\bar\chi)=p$,
since $\chi(-1)=1$. The cubic Jacobi sum evaluation identifies
$J+\bar J$ with the unique integer $L\equiv1\pmod3$ such that
$4p=L^2+27B^2$ for some integer $B$ \cite[\S\S8.3 and 11.4]{IR}.
Here $4\cdot4219=1^2+27\cdot25^2$, so $L=1$. We obtain
\[
       S_{p^3}(X^3)=p,\qquad
       \Gamma(\T)=\frac{p^2}{p^3}=\frac1{4219},
       \qquad 4219>2^{12}=(d-1)^{4a}.
\]
We can compute $D$ as well. Write $\chi,\chi^{-1}$ for the two geometric characters of $\mu_3$
on $\V_f$. Since $p\equiv1\pmod3$, Frobenius preserves each label. In the threefold tensor
induction each of the three factors offers a choice of $\chi$ or $\chi^{-1}$. The resulting
eight geometric lines give
\[
 \T|_G\simeq\mathbf 1^{\oplus2}\oplus\chi^{\oplus3}
                    \oplus(\chi^{-1})^{\oplus3}.
\]
Frobenius cyclically rotates the three choices. The six mixed choices form two cycles of
length three, so their trace at every $hF$, $h\in G$, is zero. The two constant choices give
different lines with the same geometric character, since $\chi^3=(\chi^{-1})^3=\mathbf 1$.
Their two Frobenius traces add to a single coefficient for this type after normalization as in
\eqref{eq:c:decomposition}. Their combined contribution is nonzero, since at $u=1$ the trace
of $\T$ is $-S_{p^3}(X^3)=-p$. The trivial type consequently has multiplicity $m_{\mathbf
1}=2$ and rank $r_{\mathbf 1}=1$. It is the only type with a nonzero coefficient. Thus
\[
                D=r_{\mathbf 1}^{\,2}=1,\qquad R^2=8^2=64 .
\]

The error in \eqref{eq:c:activebound} is therefore zero, and the normalized moment is exactly $(p-1)\Gamma=(p-1)/p$. In particular, $\Gamma$ can be smaller than one even in the range $p>(d-1)^{4a}$ used in the proof of Theorem~\ref{thm:intro:fixed}.

\section{Quantitative moment bounds over a coefficient field}
\label{sec:m:quantitative}\label{sec:r:finite}

If the coefficients lie in a proper subfield, the rank $(d-1)^a$ in the previous section counts many repeated factors. Write $q=p^{en}$ with $f$ defined over $\F_{p^e}$. There are $e$ conjugate coefficient systems, and the relative degree $n$ appears as a power of Frobenius on each one. Expressing that power trace as an alternating sum will reduce the ranks in the error estimate. The same estimate also allows us to use ramification at finite critical points. Throughout we assume $p>d$.

\subsection{The two field degrees}

For a rank $r$ and an exponent $n\ge1$, let $h_j$ be the dimension of
the Schur representation of the hook partition $(n-j,1^j)$ on a
space of dimension $r$. The index runs from $0$ to
$\min(r-1,n-1)$. The hook dimension formula gives
\[
 h_j=\binom{n-1}{j}\binom{r+n-j-1}{n}.
\]
The hooks enter because their alternating traces compute the trace of
the $n$th power of Frobenius. Passing from the coefficient field to
the prime field then raises the rank of each hook to its $e$th power.
This accounts for the two field degrees in the following estimate.

\begin{theorem}[Explicit moment bound]\label{thm:m:quant}\label{thm:main:adams}\label{thm:main:finite}
Let $f\in\F_{p^e}[X]$ have degree $d\ge2$ and let $q=p^{en}$. Take
$r=d-1$. Suppose $p>d$ and
\begin{equation}\label{eq:c:fixedsharp}
                  p-1>\left(\sum_j h_j^{2e}-1\right)\sqrt p .
\end{equation}
Either of the following hypotheses implies $S_q(f)\ne0$.
\begin{enumerate}
\item $\gcd(d,q-1)>1$.
\item For a rational critical point $c\in\F_q$, write
$f(c+Z)=f(c)+A_cZ^{e_c}+\cdots$, with $A_c\ne0$ and $e_c\ge2$.
For some $b\in\F_p$ the sum
\begin{equation}\label{eq:r:clusters}
 B_b=\sum_{\substack{c\in\F_q,\ f'(c)=0\\
                 \Tr_{\F_q/\F_p} f(c)=b}} S_q(A_cZ^{e_c})
\end{equation}
is nonzero. Each critical point occurs once.
\end{enumerate}
In particular, writing $R=\sum_jh_j^e$, the simpler bound
$p>\max\{d,R^4\}$ suffices. Under $p>d$ one may also use
$p-1>(R^2-1)\sqrt p$.
\end{theorem}

For $n=1$ there is one hook and $R=(d-1)^a$. We recover the fixed-extension estimate, including the sharper centering at $(p-1)\Gamma$ in \eqref{eq:c:activebound}. For a character $z\mapsto\psi_q(uz)$
the quantitative bound applies to $uf$ with its own coefficient
field and, in the second assertion, its own critical-point blocks.

For $e=1$ the unsigned sum of the hook dimensions is
\begin{equation}\label{eq:c:rankpolynomial}
 R_r(n)=\sum_{k=1}^{\min(r,n)}2^{k-1}\binom rk\binom{n-1}{k-1}
       \le 2^{r-1}\binom{n+r-1}{r-1}.
\end{equation}
Indeed, the Pieri rule counts every hook twice in the positive-degree part
of the product of the generating series for complete and elementary symmetric
functions. Specializing all $r$ variables to one gives
$\sum_{n\ge1}R_r(n)T^n=\tfrac12[((1+T)/(1-T))^r-1]$.
Expand $((1+T)/(1-T))^r=(1+2T/(1-T))^r$ to obtain the formula.
Vandermonde's identity gives the bound. Since $R_r(n)$ has degree
$r-1$ in $n$ and $R\le R_r(n)^e$, at fixed $d,e$ this gives an explicit
sufficient bound polynomial in $n$, of degree at most $4e(d-2)$.

\subsection{Powers of Frobenius over a coefficient field}

Form $\V_f$ over $\F_{p^e}$. Let $\mathbb S_j$ denote the Schur
functor of the hook $(n-j,1^j)$ on a rank $d-1$ sheaf. The Adams
identity says that for every endomorphism $A$,
\begin{equation}\label{eq:c:adamstrace}
        \sum_j(-1)^j\Tr(\mathbb S_j A)=\Tr(A^n).
\end{equation}
To verify the hook identity \cite[Eq.~(2.2)]{MS}, put $D(T)=\det(1-TA)$. The coefficient of $T^n$ in $-TD'(T)/D(T)$
is $\Tr(A^n)$, by factoring the determinant into its eigenvalues.
The coefficients of $D(T)$ are the signed exterior-power traces, and
those of its reciprocal are the symmetric-power traces. Hence this
same coefficient is the sum of the traces on
$\bigwedge^i\otimes\operatorname{Sym}^{n-i}$ with weights
$(-1)^{i-1}i$ for $1\le i\le n$. By the Pieri rule only hooks
occur. The hook $(n-j,1^j)$ occurs once for $i=j+1$ and once for
$i=j$ if $j>0$. Its combined coefficient is $(-1)^j$.
Hooks with more than $d-1$ rows vanish on our sheaf.
Each $\mathbb S_j\V_f$ is a summand of $\V_f^{\otimes n}$. Thus it
has weight $n$, rank $h_j$, and the same two ramification bounds.

Tensor-induce each hook sheaf from $\F_{p^e}$ to $\F_p$, then take
the alternating sum of their traces. The sign $(-1)^j$ thus occurs
once for either parity of $e$. Let $\T$ be the ordinary tensor
induction of $\V_f|_{\F_q}$ to $\F_p$. For any $g$ in the degree-one
coset, the cycle trace identity \eqref{eq:c:ordinaryinduction}
and the Adams identity give
\begin{equation}\label{eq:r:cosetadams}
 \sum_j(-1)^j\Tr(g^e\mid\mathbb S_j\V_f)
   =\Tr((g^e)^n\mid\V_f)
   =\Tr(g\mid\T).
\end{equation}
Each tensor-induced hook has weight $en=a$, rank $h_j^e$, and the
same ramification bounds as $\T$. At $g=\Frob_{p,u}$ their alternating
trace is therefore $-S_q(uf)$.

\begin{proof}[Proof of the gcd assertion of Theorem~\ref{thm:m:quant}]
The nonzero trace of $\T$ over $v=0$ in the proof of
Theorem~\ref{thm:intro:fixed} gives $\Gamma>0$. To sharpen the error
bound, expand the alternating trace in \eqref{eq:r:cosetadams} using
\eqref{eq:c:decomposition}. Choose a common pure arithmetic extension
$\B_i$ for each Frobenius-fixed geometric type of the induced hooks.
Now $c_i$ is the alternating sum of its multiplicity traces across the
hooks. With the same choices for $\T$, independence of the traces on
the degree-one coset gives the same coefficients on both sides of
\eqref{eq:r:cosetadams}, with absent types assigned coefficient zero.
In particular $\sum_i|c_i|^2=\Gamma$.

Apply \eqref{eq:c:activebound} to $\T$. We only need to bound $D=\sum_{c_i\ne0}r_i^2$ using the hooks in \eqref{eq:r:cosetadams}.

Assign each type with $c_i\ne0$ to one hook summand in which it occurs.
If $I_j$ is the set assigned to the $j$th summand, its rank gives
\[
  \sum_{i\in I_j}r_i\le h_j^e,\qquad
  \sum_{i:\,c_i\ne0}r_i^2
     =\sum_j\sum_{i\in I_j}r_i^2
     \le\sum_j\left(\sum_{i\in I_j}r_i\right)^2
     \le\sum_j h_j^{2e}.
\]
Substituting this rank bound gives
\[
      \frac Mq\ge \left(p-1-\left(\sum_j h_j^{2e}-1\right)\sqrt p\right)\Gamma .
\]
Condition~\eqref{eq:c:fixedsharp} makes this strictly positive.
The simpler bounds follow from $\sum_j h_j^{2e}\le R^2$ and
$p-1-(R^2-1)\sqrt p=\sqrt p(\sqrt p-R^2)+\sqrt p-1$.
\end{proof}

The finite critical-point condition will give another nonzero
character value and hence the same estimate.

\subsection{Critical values with the same trace}
Every rational critical point contributes a monomial sum at scalar
infinity. Points with the same critical trace can contribute opposite sums. We compute their arithmetic traces
before applying the moment estimate.

\begin{lemma}[Arithmetic stationary phase]\label{lem:r:stationary}
Put $N=\operatorname{lcm}(2,\ldots,d)$. For the pullback $u=v^N$, the local representation of $\V_f$ at $v=\infty$ has the decomposition
\[
  (\V_f|_{u=v^N})_{\eta_\infty}\ \simeq\
    \bigoplus_{c:\, f'(c)=0}
       \Lc_{\psi(f(c)v^N)}\otimes
       H_c^1(\A^1_{\overline\F_p},\Lc_{\psi(A_cZ^{e_c})}).
\]
Here $\eta_\infty$ denotes the local generic point, and $c$ runs over distinct geometric critical points. The cohomology space in each summand is constant on the punctured neighbourhood. Frobenius permutes the summands by permuting $c$. For $c\in\F_q$ the trace on its constant factor is $-S_q(A_cZ^{e_c})$.
\end{lemma}
\begin{proof}
Over the field of $c$ the formal coordinate
\[
 Z=(X-c)\left(\frac{f(X)-f(c)}{A_c(X-c)^{e_c}}\right)^{1/e_c}
\]
is defined by taking the root with constant term one. The identity
$f(X)-f(c)=A_cZ^{e_c}$ identifies the ramified local cover with the
monomial cover over that field, including its Frobenius action.
The ramified part of the permutation representation at a branch
value is the direct sum of the augmentation representations of all
ramified points over it. The arithmetic local Fourier transform takes
each of these to the local transform for the monomial, tensored with
$\Lc_{\psi(f(c)u)}$ by translation
\cite[Theorem 2.4.3]{LaumonFT}. For the monomial family itself the
substitution $Y=v^{N/e_c}Z$ identifies this pullback with the constant
cohomology in the statement. This determines the unramified multiplier
as well as inertia. The local factor at $c$ has rank $e_c-1$ by the scalar-family
calculation for a monomial. This is also the multiplicity of $c$ in
$f'$, since $p>d$. The local ranks therefore sum to $\deg f'=d-1$,
the rank of the whole family.
\end{proof}

\begin{proof}[Proof of the finite ramification assertion of Theorem~\ref{thm:m:quant}]
Use the ordinary tensor induction from $\F_q$ and the character
identity \eqref{eq:r:cosetadams}. Tensor induction commutes with
$u=v^N$. The tensor of the local decompositions in the lemma has
summands indexed by the critical points chosen in the $a$ successive
conjugate factors. Every degree-one local element permutes these
tuples by cyclic permutation and Frobenius. Only the fixed tuples
can contribute to the trace. They follow one critical point around
the cycle and close precisely for $c\in\F_q$. On a fixed tuple the
Artin--Schreier factors multiply to $\Lc_{\psi(bv^N)}$, where
$b=\Tr_{\F_q/\F_p}f(c)$. Additivity of the character sheaf and its
descent identify this product arithmetically: it is the character of
the sum of the $a$ conjugate coefficients. On the constant factors
the cycle trace is $-S_q(A_cZ^{e_c})$.

Choose a degree-one lift $F$ of Frobenius in this local group. Write
$\theta_b$ for the restriction of $\Lc_{\psi(bv^N)}$ to wild inertia
and $\tau_b$ for its nonzero value at $F$. The preceding computation
gives
\[
 \Tr(hF\mid\T)=-\sum_b\tau_b B_b\theta_b(h).
\]
For $b\ne b'$ the quotient $\theta_b/\theta_{b'}$ has Swan conductor
$N$, since $p\nmid N$. The characters are thus distinct on wild
inertia and factor through a common finite quotient $I$. The trace in
the displayed formula also factors through $I$ as a function of $h$.
Character orthogonality extracts each block:
\[
 \frac1{|I|}\sum_{h\in I}\Tr(hF\mid\T)\overline{\theta_b(h)}
       =-\tau_b B_b .
\]
If $B_b\ne0$ for some $b$, the trace is nonzero on the degree-one
coset. This explains why critical points must be grouped by the trace
of their critical value.
The hook-rank estimate proved for the first assertion of
Theorem~\ref{thm:m:quant} therefore applies with $\Gamma>0$. This gives
$M>0$ under the stated bound, also when $p$ divides $a$.
\end{proof}

\begin{corollary}[Isolated traces and clusters]\label{cor:r:isolated}\label{cor:r:cluster}
Suppose that, among the critical points rational over $\F_q$ whose
critical values have a prescribed trace $b$, exactly one has
$\gcd(e_c,q-1)>1$. Then $B_b\ne0$. More generally, discard the points
with $\gcd(e_c,q-1)=1$. If some prime $s\mid q-1$ divides every
remaining $e_c$ and does not divide the number of remaining points,
then $B_b\ne0$.
\end{corollary}
\begin{proof}
The discarded monomials permute the field and have sum zero.
Lemma~\ref{lem:pre:orbits} gives the first assertion and, in the
second, makes each remaining term congruent to $1$ modulo
$s\Z[\zeta_p]$.
\end{proof}

A rational branch explains the geometric appeal of this criterion.
At infinity the divided difference $(f(X)-f(Y))/(X-Y)$ has distinct
simple directions $X=\xi Y$ with $\xi^d=1$, $\xi\ne1$. Above a critical
point $(c,c)$ the corresponding tangent cone is
$A_c\prod_{\xi^{e_c}=1,\,\xi\ne1}(U-\xi V)$ in coordinates
$U=X-c$, $V=Y-c$. A nontrivial $e_c$th root in $\F_q$ gives a smooth
rational point of the blowup, since the corresponding tangent direction
is simple. The branch through it belongs to a unique geometric component,
which is therefore defined over $\F_q$. The arithmetic coefficient
attached to these branches can nevertheless vanish.

\begin{example}\label{ex:r:cancellation}
Let $f=X^2(X-1)^2(X-2)$ over $\F_p$, with $p\equiv11\pmod{328}$.
Its derivative is $X(X-1)(5X^2-11X+4)$. The quadratic has discriminant
$41$, a nonsquare since $(41/p)=(11/41)=-1$. The two rational critical
points $0,1$ have critical value zero and local coefficients $-2,-1$.
As $(2/p)=-1$, Lemma~\ref{lem:pre:quadratic} gives
$B_0=(\chi(-2)+\chi(-1))G_p=0$. Every other block is empty.
Nevertheless $S_p(f)\ne0$, since $f(0)=f(1)$ and $f$ cannot permute
$\F_p$.
\end{example}

Here the contributions from the two rational branches cancel in $B_0$. When a simple critical point is the only ramified point above its value, its inertia gives a transposition and Theorem~\ref{thm:intro:monodromy} proves nonvanishing. This leaves a local question.

\Needspace{3.8\baselineskip}
\begin{question*}
Suppose the curve $(f(X)-f(Y))/(X-Y)=0$ has an $\F_q$-rational branch above $(c,c)$ for a critical point $c\in\F_q$. Must $S_q(f)\ne0$ when $p$ is sufficiently large in terms of $d$, uniformly in $a$?
\end{question*}

\section{The first nonzero coefficient and the inverse at infinity}
\label{sec:u:coefficients}

The rational-branch question asks for a bound uniform in the extension degree $a$. The ranks in the moment estimates can grow with $a$, so we turn to the $p$-adic valuation of $S_q(f)$. Consider the
coefficient of $X^{p-1}$ in successive powers of $f$. If the first
nonzero coefficient occurs early enough, its index determines the
exact valuation of $S_q(f)$. An inverse branch at infinity will
give a bound on this index independent of $a$.

\subsection{A unique term of least valuation}

Fix an embedding of the cyclotomic field generated by the values of
$\psi_q$ into $\overline{\Q}_p$, and normalize $v_p(p)=1$. A nonzero
constant term of $f$ only multiplies $S_q(f)$ by a root of unity and
therefore does not affect its valuation. For a polynomial with
$f(0)=0$, write
\[
 H_w(f)=[X^{p-1}]\frac{f(X)^w}{w!}\qquad(0\leq w<p).
\]
These are elements of $\F_q$, since $w!$ is invertible in the
indicated range. If $H_w(f)\ne0$, then $dw\geq p-1$.

\begin{lemma}[The first coefficient criterion]\label{lem:u:carry}
Suppose $p>d\ge2$, $f\in\F_q[X]$ has degree $d$, and $f(0)=0$.
Suppose that $W<p-1$ is the least index for which $H_W(f)\ne0$.
Set $\Delta=dW-(p-1)$. If
\begin{equation}\label{eq:u:carrycondition}
 p-1>2\Delta,
\end{equation}
or if $p-1=2\Delta$ and at least one of $p-2,2p-1$ is not divisible by $d$, then
\begin{equation}\label{eq:u:valuation}
 v_p(S_q(f))=\frac{aW}{p-1}.
\end{equation}
\end{lemma}

The excess $\Delta$ measures how far the first nonzero coefficient lies beyond the degree bound $dw\ge p-1$. For $d\ge4$ one may simply require $p-1\ge2\Delta$, since a common divisor of $p-2$ and $2p-1$ divides three.

\begin{proof}
Take the Artin--Hasse series
\[
 E_p(Z)=\exp\!\left(\sum_{r\ge0}Z^{p^r}/p^r\right)\in\Z_p[[Z]]
\]
and choose $\varpi$ with $E_p(\varpi)=\zeta_p$. Integrality follows from the product $\prod_{p\nmid n}(1-Z^n)^{-\mu(n)/n}$, and inversion of $E_p(Z)-1=Z+\cdots$ gives $v_p(\varpi)=1/(p-1)$. Write $v_\varpi=(p-1)v_p$. For the Teichm\"uller lift $\widehat t$ of $t\in\F_q$, Dwork's splitting identity is
\begin{equation}\label{eq:u:splitting}
 \prod_{i=0}^{a-1}E_p(\varpi\widehat t^{\,p^i})
       =\zeta_p^{\Tr_{\F_q/\F_p}(t)}.
\end{equation}
Indeed, periodicity makes the logarithm of the left side equal to $(\sum_i\widehat t^{p^i})\log E_p(\varpi)=0$. The torsion principal units in the unramified extension of $\Q_p(\zeta_p)$ containing $\widehat t$ form $\mu_p$. Comparison modulo $\varpi^2$ selects the exponent in \eqref{eq:u:splitting}. See also \cite[Section~2.1]{OY}.

Write $f=\sum_{j=1}^d a_jX^j$, and form the one-variable splitting
series
\begin{equation}\label{eq:u:C}
 \prod_{j=1}^d E_p(\varpi\widehat a_jX^j)=\sum_{N\ge0}C_NX^N.
\end{equation}
A term indexed by nonnegative integers $n_1,\ldots,n_d$
has degree $\sum_j jn_j=N$ and valuation at least $\sum_j n_j$.
Since $\sum_j jn_j\leq d\sum_j n_j$, this gives the general bound
\begin{equation}\label{eq:u:rawvaluation}
 v_\varpi(C_N)\ge N/d.
\end{equation}
This bound alone does not detect the possible cancellation in
$H_w(f)$. At the central index $N=p-1$ we can be more precise.
Write $C_{p-1}=\sum_{m\ge0}\varpi^m h_m$ with $h_m$ in the
unramified ring of integers.
For $m<p$ the identity $[Z^n]E_p(Z)=1/n!$ for $n<p$ gives
\[
 h_m=[X^{p-1}]\frac{(\sum_j\widehat a_jX^j)^m}{m!},
 \qquad h_m\bmod p=H_m(f).
\]
If $m<W$, then $H_m(f)=0$ makes $h_m$ divisible by $p$, rather
than merely by $\varpi$. Thus the term $\varpi^m h_m$ has valuation at least
$m+p-1>W$. The terms with $m>W$ also have larger valuation.
Consequently
\begin{equation}\label{eq:u:centralC}
 v_\varpi(C_{p-1})=W,
 \qquad \varpi^{-W}C_{p-1}\bmod\varpi=H_W(f).
\end{equation}

Let $\sigma$ act as Frobenius on the unramified coefficients and fix $\varpi$. Summing the splitting identity over the field gives
\begin{equation}\label{eq:u:sumbig}
 S_q(f)=q+(q-1)
 \sum_{\substack{N_i\ge0,\ \sum_iN_ip^i>0\\(q-1)\mid\sum_iN_ip^i}}
           \prod_{i=0}^{a-1} C_{N_i}^{\sigma^i}.
\end{equation}
The all-zero tuple contributes $q$. For every other tuple, orthogonality on $\F_q^\times$ gives the divisibility condition and the factor $q-1$.

For each tuple in the sum, write $\sum_iN_ip^i=c_0(q-1)$.
There are positive integer cyclic carries satisfying
\begin{equation}\label{eq:u:carries}
 N_i=pc_{i+1}-c_i,\qquad c_a=c_0.
\end{equation}
To see the divisibility explicitly, read indices modulo $a$ and put
\[
       c_i=\frac{\sum_{j=0}^{a-1}p^jN_{i+j}}{q-1}.
\]
The numerator is a positive integer because the $N_i$ are nonnegative integers and at least one is positive. Multiplication by $p^i$ takes it to $\sum_{j=0}^{a-1}p^jN_j$ modulo $q-1$, since $p^a\equiv1\pmod{q-1}$. The divisibility in \eqref{eq:u:sumbig} and $\gcd(p,q-1)=1$ therefore give $c_i\in\Z_{\ge1}$. Subtracting the two numerators yields $pc_{i+1}-c_i=N_i$. When all $c_i=1$, all $N_i=p-1$, and the valuation is $aW$.

For any choice of carries, put $K=\sum_i(c_i-1)$ and let $b$ count
the indices $i$ for which $(c_i,c_{i+1})\ne(1,1)$. Indices are
cyclic. Every carry $c_j>1$ contributes at least one to $K$ and
occurs in at most two pairs, $(c_{j-1},c_j)$ and $(c_j,c_{j+1})$.
Every pair counted by $b$ contains such a carry. Consequently
\[
 b\le 2\,\#\{j:c_j>1\}\le 2K .
\]

At each of the $a-b$ positions with $(c_i,c_{i+1})=(1,1)$ we have
$N_i=p-1$, and \eqref{eq:u:centralC} gives the exact valuation
$W=N_i/d+\Delta/d$. At each of the other $b$ positions we use the
general bound $v_\varpi(C_{N_i})\ge N_i/d$. Since Frobenius preserves
the valuation, the product in \eqref{eq:u:sumbig} has valuation at
least $\bigl(\sum_i N_i+(a-b)\Delta\bigr)/d$.
Summing \eqref{eq:u:carries} cyclically gives
$\sum_i N_i=(p-1)\sum_i c_i=(p-1)(a+K)$. Thus
\[
\begin{aligned}
 v_\varpi\!\left(\prod_i C_{N_i}^{\sigma^i}\right)
 &\ge \frac{(p-1)(a+K)+(a-b)\Delta}{d}\\
 &= \frac{a(p-1+\Delta)+(p-1)K-b\Delta}{d}\\
 &= aW+\frac{(p-1)K-b\Delta}{d}
 \ \ge\ aW+\frac{p-1-2\Delta}{d}\,K .
\end{aligned}
\]
Here $p-1+\Delta=dW$, and the last inequality uses $b\le2K$ and
$\Delta\ge0$. If $p-1>2\Delta$, every $K>0$ therefore gives
valuation strictly greater than $aW$.

At the endpoint $p-1=2\Delta$ we have $\Delta>0$, so equality
for $K>0$ would require $b=2K$. Each carry exceeding one must
then equal $2$, and no two can be adjacent, since they would share
a pair. Such an isolated $2$ gives the pairs $(1,2)$ and $(2,1)$,
with exponents $2p-1$ and $p-2$, respectively. By hypothesis at
least one exponent is not divisible by $d$. At that position
$N_i/d$ is not an integer, whereas a finite $v_\varpi(C_{N_i})$
is an integer. Hence \eqref{eq:u:rawvaluation} is strict there,
and the entire product again has valuation greater than $aW$.

Thus only $K=0$ can give valuation $aW$. For $K=0$, all $c_i=1$ and all $N_i=p-1$;
this is one tuple. Its leading coefficient in~\eqref{eq:u:sumbig} is
\[
 -\prod_{i=0}^{a-1}H_W(f)^{p^i}
 =-\operatorname{N}_{\F_q/\F_p}(H_W(f))\ne0.
\]
Also $v_\varpi(q)=a(p-1)>aW$. The series in
\eqref{eq:u:sumbig} converges:~\eqref{eq:u:rawvaluation} makes only
finitely many tuples relevant below any fixed valuation bound.
There is therefore no cancellation of the unique least-valuation
term. Dividing its valuation by $p-1$ proves~\eqref{eq:u:valuation}.
\end{proof}

Removing a constant also preserves the first nonzero coefficient
itself. For $w<p$ and $c\in\F_q$,
\[
 H_w(f+c)=\sum_{j=0}^{w}\frac{c^{w-j}}{(w-j)!}H_j(f).
\]
Thus if $H_0,\ldots,H_{W-1}$ vanish, the same is true after
adding $c$, and $H_W(f+c)=H_W(f)$. We may therefore calculate
these initial coefficients before or after removing the constant
term, while keeping the hypothesis $f(0)=0$ in the splitting proof.

There is also a bound requiring no information about the first coefficient. Every nonconstant degree-$d$ polynomial satisfies
\begin{equation}\label{eq:u:affine}
              v_p(S_q(f))\ge a/d,\qquad v_p(0)=+\infty .
\end{equation}
In fact all nonzero tuples in \eqref{eq:u:sumbig} have $\sum_iN_i=(p-1)\sum_i c_i\ge a(p-1)$, and the bound follows from \eqref{eq:u:rawvaluation}. For degree one the sum is zero by orthogonality.

\subsection{Inverse branches and their poles}
\label{sec:u:inverse}

The coefficient criterion reduces nonvanishing to finding an early
nonzero $H_w(f)$. To locate it geometrically, we read the same
coefficients from an inverse branch. A linear combination of the
branches selects the relevant coefficients, and its pole divisor on
the Galois closure bounds how many initial coefficients can vanish.

For the coefficient calculation we subtract $f(0)$ and divide by the leading coefficient. Indeed
\[
               H_w(Af)=A^wH_w(f) \qquad(A\in\F_q^\times).
\]
Thus both the first nonzero index $W$ and the conclusion of Lemma~\ref{lem:u:carry} apply to the original polynomial. In the inverse-branch calculation we may consequently write $f$ itself as monic, with $f(0)=0$.

There is a unique inverse branch
\begin{equation}\label{eq:u:inverse}
 x(T)=T+b_0+\sum_{m\ge1} b_m T^{-m},
 \qquad f(x(T))=T^d .
\end{equation}
Its coefficients are determined successively since $d$ is invertible. Put $k=\overline{\F}_p$ and choose a primitive $d$th root of unity $\zeta\in k$. The roots of $f(X)-T^d$ are $x(\zeta^jT)$ for $0\le j<d$. For $1\le s<d$ define their Fourier resolvent
\begin{equation}\label{eq:u:resolvent}
 h_s(T)=\sum_{j=0}^{d-1}\zeta^{-sj}x(\zeta^jT).
\end{equation}
In the sum defining $h_s$, the multiplier of a term $bT^e$ is
$\sum_{j=0}^{d-1}\zeta^{(e-s)j}$. It equals $d$ if
$e\equiv s\pmod d$ and zero otherwise. Thus $h_1$ has leading
term $dT$, while for $2\le s<d$ we have
\[
 h_s(T)=d\sum_{\substack{m\ge1\\m\equiv-s\pmod d}}b_mT^{-m}.
\]
We shall use $h_s$ both as a Laurent series at the chosen point
above infinity and as a rational function on the Galois closure.

\begin{lemma}[The inverse-coefficient identity]\label{lem:u:lagrange}
For the monic polynomial in \eqref{eq:u:inverse} and $1\le m$ with $m+1<p$,
\begin{equation}\label{eq:u:lagrange}
                  [X^{-1}] f(X)^{m/d}=-m b_m .
\end{equation}
Here the Laurent expansion at infinity begins with $X^m$. In particular, if $dw=p+m$ with $w<p$, then
\begin{equation}\label{eq:u:Hinverse}
                w!\,H_w(f)=[X^{p-1}]f(X)^w=-m b_m .
\end{equation}
\end{lemma}
\begin{proof}
For a Laurent series $A(X)$ at infinity, the residue change of variable $X=x(T)=T+O(1)$ gives
\[
             [X^{-1}]A(X)=[T^{-1}]A(x(T))\,x'(T).
\]
This identity is valid in every characteristic. For example one may lift the coefficients of the change of variable to characteristic zero, use invariance of the formal residue there, and reduce. For each monomial of $A$ the residue uses only integer polynomial expressions in the coefficients of $x(T)$, since its leading coefficient is one. Only finitely many monomials can contribute. Taking the unique Laurent $d$th root of $f$ with leading term $X$ gives $f(x(T))^{1/d}=T$. Hence
\[
             [X^{-1}] f(X)^{m/d}
                =[T^{-1}] T^m x'(T)=-m b_m .
\]
For the coefficient that occurs in the sum, use the same substitution directly. In characteristic $p$ the identity $x(T)=T(1+O(T^{-1}))$ gives
\[
 x(T)^{-p}=T^{-p}(1+O(T^{-p})).
\]
Consequently
\[
 \begin{aligned}
 [X^{p-1}]f(X)^w
     &=[X^{-1}]X^{-p}f(X)^w\\
     &=[T^{-1}]\,x(T)^{-p}T^{dw}x'(T)
       =[T^{-1}]T^m x'(T)=-m b_m .
 \end{aligned}
\]
Indeed $dw=p+m$, and all discarded powers of $T$ have exponent at most $m-p<-1$. This proves \eqref{eq:u:Hinverse}.
\end{proof}
\begin{lemma}[The pole bound]\label{lem:u:poles}
Let $p>d$, let $G$ be the geometric monodromy group of $f$, and
put $n=|G|/d$. If $s\ne1$ and $h_s\ne0$, then its first nonzero
term has the form $d b_M T^{-M}$, where
\begin{equation}\label{eq:u:Mbound}
 1\le M\le n-1,\qquad M\equiv-s\pmod d.
\end{equation}
\end{lemma}

\begin{proof}
Consider the smooth projective curve of the splitting field of
$f(X)-z$ over $k(z)$, where $k=\overline{\F}_p$. At $z=\infty$
adjoin $T$ with $T^d=z$. The local extension
$k((T^{-1}))/k((z^{-1}))$ is totally ramified of degree $d$, since
$z^{-1}=(T^{-1})^d$. All the roots $x(\zeta^jT)$ lie in this
extension by \eqref{eq:u:inverse}. Moreover, the automorphisms
$T\mapsto\zeta^jT$ give $d$ distinct conjugates of $x(T)$, since
their leading terms are $\zeta^jT$. Thus even one root generates this
local extension, and the ramification index above infinity is $d$.

The global cover is Galois, so every place $P$ above infinity has
this same ramification index $e_P=d$. Its residue degree $f_P$ is
one because $k$ is algebraically closed. The degree formula gives
\[
 |G|=\sum_{P\mid\infty}e_P f_P
     =d\,\#\{P:P\mid\infty\}.
\]
There are therefore $n=|G|/d$ possible poles for each root function
$x$. Indeed, $f(X)-z$ is monic with coefficients regular at every
finite place, so $x$ is integral there. At each place $P$ above
infinity, $z$ has a pole of order $d$. The equation $f(x)=z$
forces $x$ to have a pole there, and its order is one because
$\operatorname{ord}_P f(x)=d\operatorname{ord}_P x$. Thus any
constant linear combination of the roots has at most a simple pole
at each of these $n$ places.

At the chosen point with local parameter $T^{-1}$, the $T$ term
of $h_s$ vanishes when $s\ne1$, and its constant term vanishes
because $s\ne0$. If $h_s\ne0$, its first term is
$d b_M T^{-M}$, with $M\ge1$ and $M\equiv-s\pmod d$.
Let $P$ be this point, and write $(h_s)_0$ and $(h_s)_\infty$
for the zero and pole divisors. At $P$ we have a zero of order
$M$. A pole can occur only at one of the other $n-1$ points over
infinity, and there it is at most simple. Hence
\[
 M=\operatorname{ord}_P(h_s)
 \le \deg (h_s)_0=\deg (h_s)_\infty\le n-1.
\]
\end{proof}

\Needspace{6\baselineskip}
\begin{proposition}[A necessary relation for vanishing]\label{prop:u:relation}
Assume $p>d$ and $p-1>2|G|/d$. Let $s$ be the representative of
$p\bmod d$ in $\{1,\ldots,d-1\}$, and form $h_s$ from the monic
normalization of $f-f(0)$. If $S_q(f)=0$, then
\begin{equation}\label{eq:u:necessary}
 s\ne1,\qquad
 h_s(T)=\sum_{j=0}^{d-1}\zeta^{-sj}x(\zeta^jT)=0 .
\end{equation}
If $h_s\ne0$, the exact valuation is
\[
 v_p(S_q(f))=\frac{aW}{p-1},\qquad
 W=\begin{cases}
 (p-1)/d,&s=1,\\[2pt]
 (p+M)/d,&s\ne1,
 \end{cases}
\]
where $T^{-M}$ is the first nonzero power in $h_s(T)$ when $s\ne1$. Thus $M$ is its order of vanishing in the local parameter $T^{-1}$, as in Lemma~\ref{lem:u:poles}.
\end{proposition}

Thus sufficiently large characteristic turns vanishing of an
exponential sum into an exact linear relation between algebraic
functions. The relation is over $k$ and does not depend on the
extension degree used to form the exponential sum.

\begin{proof}
For $s=1$, the coefficient $H_{(p-1)/d}(f)$ is
$1/((p-1)/d)!$ for the monic normalization, and all earlier coefficients vanish
by degree. Lemma~\ref{lem:u:carry} applies with $\Delta=0$.

Suppose $s\ne1$ and $h_s\ne0$. Let $M$ be the index of its
first nonzero term. Since $M\equiv-p\pmod d$, the integer
$W=(p+M)/d$ has excess
\[
 \Delta=dW-(p-1)=M+1\le |G|/d < (p-1)/2 .
\]
In particular $M+1<p$, and $W<p-1$ since $d\ge3$.
Lemma~\ref{lem:u:lagrange} now gives
$H_W(f)=-M b_M/W!\ne0$ in the monic normalization. Earlier indices $w$ with $dw<p-1$ vanish by
degree. Every remaining earlier index corresponds to
$m=dw-p$ with $1\le m<M$ and $m\equiv-s\pmod d$; the defining
choice of $M$ gives $b_m=0$, hence $H_w(f)=0$. The two
omitted possibilities $m=-1,0$ would give respectively
$d\mid p-1$ or $d\mid p$, both excluded here. Thus $W$ is
indeed the first nonzero index. Lemma~\ref{lem:u:carry}
gives the stated finite valuation. Its contrapositive yields
the identity \eqref{eq:u:necessary} on the Galois closure.
\end{proof}

\section{Monodromy criteria for uniform nonvanishing}
\label{sec:u:double-transitivity}

Proposition~\ref{prop:u:relation} converts a zero sum into a linear
relation on the roots of the covering. The two group conditions in
Theorem~\ref{thm:intro:monodromy} give different ways to exclude this
relation. For a related use of Schur's method, see M\"uller
\cite[Theorem~1 and Corollary~3]{Mueller}.

\begin{proof}[Proof of Theorem~\ref{thm:intro:monodromy}]
Work over $k=\overline{\F}_p$. Write $x_j=x(\zeta^jT)$ for the roots
in the splitting field $L$ and let $s$ represent $p$ modulo $d$.
By Proposition~\ref{prop:u:relation} it suffices to prove $h_s\ne0$ under either group hypothesis. Suppose to the contrary that
\[
              \sum_{j=0}^{d-1}\zeta^{-sj}x_j=0.
\]
All the coefficients are distinct since $p>d$ and $\gcd(s,d)=1$.

Suppose first that $G$ contains the transposition $(i\ j)$. It fixes
the constants and every root other than $x_i$ and $x_j$. Subtracting
the transformed relation from the original gives
\[
         (\zeta^{-si}-\zeta^{-sj})(x_i-x_j)=0.
\]
Both factors are nonzero, a contradiction.

Suppose that $G$ is doubly transitive. With $e_j$ the coordinate vectors attached to the roots, write
\[
 k^d=k(1,\ldots,1)\oplus V,\qquad
 V=\{(c_j)_j:\textstyle\sum_j c_j=0\},\qquad
 \Phi(e_j)=x_j .
\]
The first summand consists of all constant vectors. The projection onto it replaces every coordinate by the mean, which exists since $p>d$. The second summand is the augmentation representation. Its irreducibility for a doubly transitive group is classical (see \cite[proof of Corollary~3]{Mueller}). Here is the argument over $k$.

A matrix $A=(a_{ij})$ commutes with $G$ exactly when conjugation by each permutation matrix fixes $A$, or equivalently when
\[
                    a_{g(i),g(j)}=a_{ij}\qquad(g\in G).
\]
There are only two orbits of ordered pairs, distinguished by $i=j$ and $i\ne j$. Thus $A$ is a linear combination of the identity and the all-ones matrix. Its restriction to $V$ is scalar. Since $p\nmid |G|$, every $G$-submodule has an invariant complement. A proper nonzero submodule of $V$ would give a nonscalar commuting projection on $V$, extended by zero on the constant line. This proves irreducibility.

The root map $\Phi:k^d\to L$ is $G$-equivariant, and $\Phi(e_i-e_j)=x_i-x_j\ne0$ for $i\ne j$. Hence it is injective
on $V$. Yet $\sum_{j=0}^{d-1}\zeta^{-sj}=0$ by the geometric-series
formula, so $(\zeta^{-sj})_j$ is a nonzero vector of $V$ that the
displayed relation sends to zero. This contradiction proves
the second case.

Finally, for any $u\in\F_q^\times$ the cover defined by $uf$ is the
cover defined by $f$ followed by scaling the target. Its geometric
group and action on the roots are the same. Applying the argument to
$uf$ proves the result for every nontrivial additive character.
\end{proof}

\begin{proof}[Proof of Corollary~\ref{cor:intro:qslope}]
The proof of Theorem~\ref{thm:intro:monodromy} gives $h_s\ne0$ for $s\equiv p\pmod d$. By Proposition~\ref{prop:u:relation}, $v_q(S_q(f))=1/d$ when $s=1$. Otherwise the first nonzero term of $h_s$ has index $M$ with $1\le M\le |G|/d-1$. Since $v_q=v_p/a$, the same proposition gives
\[
 v_q(S_q(f))=\frac{p+M}{d(p-1)}
     =\frac1d+\frac{M+1}{d(p-1)}
     \le\frac1d+\frac{|G|}{d^2(p-1)}<\frac{3}{2d}.
\]
The last inequality uses $p-1>2|G|/d$.
\end{proof}

There is a geometric test for double transitivity. The stabilizer
of one root $x_0$ has fixed field $k(x_0)$. Its orbits on the other
roots correspond to the irreducible factors over $k(x_0)$ of
$(f(X)-f(x_0))/(X-x_0)$. By Gauss's lemma, transitivity on those
roots is equivalent to absolute irreducibility of
$(f(X)-f(Y))/(X-Y)$.

Since $|G|\le d!$ and $2(d-1)!+1\ge d$ for $d\ge2$, a single
degree bound implies both $p>d$ and $p-1>2|G|/d$, namely
\begin{equation}\label{eq:u:factorial}
                   p>2(d-1)!+1.
\end{equation}
One can often detect the required transposition from a single
fiber of $f$, without computing its monodromy group.

\begin{corollary}[An isolated quadratic ramification point]
\label{cor:u:isolated}
Suppose that~\eqref{eq:u:factorial} holds. Assume that, over
$k=\overline\F_p$, some finite fiber of $f$ contains exactly one
point of ramification index two, and that every other ramification
index in that fiber is odd. Then $S_q(f)\ne0$ for every nontrivial
additive character.

In particular, it is enough that $f'$ have a simple root $c$ such
that $f(c)\ne f(c')$ for every other root $c'$ of $f'$. Neither
$c$ nor its critical value needs to be $\F_q$-rational.
\end{corollary}

\begin{proof}
The cover is tame because $p>d$. A generator of inertia at the
specified branch value has disjoint cycles whose lengths are the
ramification indices in its fiber. Let $M$ be the least common
multiple of the odd cycle lengths, with $M=1$ if there are none.
Each odd cycle raised to the $M$th power is the identity, since its
length divides $M$. The unique transposition raised to that power
is the transposition itself, since $M$ is odd. The cycles are disjoint,
so the $M$th power of the inertia generator is that transposition.
Theorem~\ref{thm:intro:monodromy} applies.

For the last assertion, the simple root $c$ has ramification index
two, and the condition on its value makes every other point of the
same fiber unramified.
\end{proof}

The criterion also gives a direct test for a composition $f=g\circ h$.
Suppose that $c$ is a simple critical point of $h$, that $g(h(c))$
is not a critical value of $g$, and that
\[
 g(h(c))\ne g(h(c'))
 \quad\text{for every other critical point $c'$ of $h$}.
\]
At every point above $g(h(c))$, the outer map $g$ is unramified.
The displayed condition leaves $c$ as the only critical point of
$h$ above that value. Ramification indices multiply in a composition,
so the fiber of $f$ has exactly one ramified point, of index two.
Corollary~\ref{cor:u:isolated} therefore applies with
$d=\deg(g)\deg(h)$. All these conditions are geometric; the
coefficients of $g$ and $h$ may lie in the full field $\F_q$.

A familiar special case is a Morse polynomial, for which every
critical point is simple and the critical values are pairwise distinct.
Its monodromy is in fact the full symmetric group, as the following
argument recalls.

\begin{corollary}[Morse polynomials]\label{cor:u:morse}
Suppose $f'$ has $d-1$ distinct roots over $k$, and their images under
$f$ are pairwise distinct. If~\eqref{eq:u:factorial} holds, then
$S_q(f)\ne0$ for every nontrivial additive character.
\end{corollary}

\begin{proof}
Each finite inertia group is generated by a transposition. The transposition criterion proves the corollary. In fact the group is $S_d$. Quotienting the Galois closure by the normal subgroup generated by finite inertia would give a tame cover of the projective line branched only at infinity. Riemann--Hurwitz excludes such a cover of degree greater than one. Thus $G$ is transitive and generated by transpositions, hence is $S_d$.
\end{proof}

For example, $X^d+bX$ with $b\ne0$ is Morse when $p>d$.
Its critical points are the distinct roots of $dX^{d-1}+b$,
and at such a point $x$ its value is $b(d-1)x/d$.
The binomial argument below gives a substantially smaller
characteristic bound for this particular family.

\begin{corollary}[Composite-degree indecomposable polynomials]
\label{cor:u:indecomp}
Suppose that $f\in\F_q[X]$ is geometrically indecomposable and
has composite degree $d$. If~\eqref{eq:u:factorial} holds, then
$S_q(f)\ne0$ for every nontrivial additive character.
\end{corollary}

\begin{proof}
Geometric indecomposability means that $f$ cannot be written as
$g\circ h$ over $k$ with both degrees greater than one. By the
intermediate-field correspondence and L\"uroth's theorem, it is
equivalent to primitivity of the monodromy action. For a
polynomial, the unique place above infinity lets the rational
functions in an intermediate decomposition be chosen as
polynomials. More explicitly, an intermediate rational function
can be given its unique pole at infinity; both maps in the
resulting decomposition then have no finite poles.
The $d$-cycle given by inertia at infinity generates a \emph{regular} cyclic group: exactly one of its elements sends any given root to any other. By the Burnside--Schur theorem \cite{EP}, a primitive group containing such a cycle is doubly transitive or has prime degree $\ell$ and is contained in
\[
 \operatorname{AGL}_1(\F_\ell)
  =\{x\mapsto ax+b : a\in\F_\ell^\times,\ b\in\F_\ell\}.
\]
Composite degree excludes the affine case, so Theorem~\ref{thm:intro:monodromy} applies.
\end{proof}

\subsection{An exact valuation for linear binomials}
\label{sec:u:uniform-examples}

For $X^d+\lambda X$, Roger Yang computed the first Newton slope and, when $p\equiv-1\pmod d$, the full Newton polygon under his hypotheses \cite{RYang}. Ouyang and Yang determined the full polygon over $\F_q$ for sufficiently large $p$ \cite[Theorem~1.1]{OY}. To compute the valuation of the single sum $S_q(AX^d+BX)$, we use the exponent of the linear term to locate the first nonzero coefficient. This gives a characteristic bound quadratic in $d$ for arbitrary $A,B\in\F_q^\times$.

\begin{theorem}[Linear binomials]\label{thm:u:linear-binomials}
Let $d\ge2$, $p>d$, and $A,B\in\F_q^\times$. Write $p-1=dk+r$, $0\le r\le d-2$. If
\[
 p-1>(d-1)\min\{2r,d-r\},
\]
then
\[
 v_p\bigl(S_q(AX^d+BX)\bigr)=\frac{a(k+r)}{p-1}.
\]
A sufficient bound independent of $r$ is $p>1+(d-1)\lfloor2d/3\rfloor$.
In particular, this sum is nonzero.  No condition on $\gcd(d,q-1)$ is
needed.
\end{theorem}

\begin{proof}
Set $W=k+r$.  Among the nonnegative
solutions of $du+v=p-1$, the unique one minimizing $u+v$ is
$(u,v)=(k,r)$: replacing one occurrence of $X^d$ by $d$
occurrences of $X$ increases the number of factors by $d-1$.
The remainder cannot be $d-1$, because that would make $d$
divide the prime $p>d$. Thus the displayed range for $r$ is
automatic. We have $k\geq1$, and both $k$ and $r$ are smaller
than $p$. Consequently,
\[
 H_W(Ax^d+Bx)=\frac{A^kB^r}{k!r!}\ne0,
 \qquad H_m(Ax^d+Bx)=0\quad(m<W),
\]
and
\[
 dW-(p-1)=(d-1)r.
\]
Lemma~\ref{lem:u:carry} proves the assertion if
$p-1>2(d-1)r$.

When $r$ is large, the inequality just obtained is wasteful.
The linear term supplies a congruence which improves the estimate.
Return to the splitting expansion in the proof of
Lemma~\ref{lem:u:carry}, before combining monomials into the
coefficients $C_N$. A term at position $i$ is indexed by
nonnegative integers $u_i,v_i$ from the factors
$E_p(\varpi\widehat A X^d)$ and $E_p(\varpi\widehat B X)$.
Its valuation is at least $u_i+v_i$, and its degree satisfies
\[
 du_i+v_i=n_i=pc_{i+1}-c_i,
 \qquad c_a=c_0,
\]
where all $c_i$ are positive integers.  Write $c_i=1+t_i$ and
$K=\sum_i t_i$.  Since $p\equiv r+1\pmod d$,
\[
 v_i\equiv r-t_i-(d-r-1)t_{i+1}\pmod d.
\]
The expression on the right is at most $r<d$. If it is
nonnegative, it is the least nonnegative representative of
its residue class; if it is negative, it is automatically at
most $v_i$. In either case,
\[
 v_i\geq r-t_i-(d-r-1)t_{i+1},
 \qquad \sum_i v_i\geq ar-(d-r)K.
\]
Using $\sum_i n_i=(p-1)(a+K)$, we obtain
\begin{align*}
 \sum_i(u_i+v_i)
 &=\frac{\sum_i n_i+(d-1)\sum_i v_i}{d}\\
 &\geq aW+\frac{p-1-(d-1)(d-r)}{d}\,K.
\end{align*}
Thus, if $p-1>(d-1)(d-r)$, every term with $K>0$ has valuation
strictly greater than $aW$. For $K=0$, each local equation is
$du_i+v_i=p-1$. The unique choice with total weight $aW$ is
therefore $u_i=k$, $v_i=r$ for every $i$. The Artin--Hasse
coefficients at these indices are $1/k!$ and $1/r!$, so the
leading coefficient of the full contribution is
$-\operatorname{N}_{\F_q/\F_p}(A^kB^r/(k!r!))$, which is
nonzero. The separate term $q$ has valuation
$a(p-1)>aW$, since $p-1-W=(d-1)k>0$.  This proves the asserted
valuation under the second inequality as well.

Combining the two estimates, it is enough that
\[
 p-1>(d-1)\min\{2r,d-r\}.
\]
For every integer $r$ in the indicated range,
\[
 \min\{2r,d-r\}\leq\left\lfloor\frac{2d}{3}\right\rfloor,
\]
which proves the theorem.
\end{proof}

\begin{corollary}\label{cor:u:minus-one-binomial}
Suppose that $d\geq3$, $p\equiv-1\pmod d$, and $p>2d-1$.
For all $A,B\in\F_q^\times$ and all $a\geq1$,
\[
 v_p\bigl(S_q(Ax^d+Bx)\bigr)
 =\frac{a\bigl(p-1+(d-1)(d-2)\bigr)}{d(p-1)}.
\]
\end{corollary}

\begin{proof}
Here $r=d-2$, so the second carry estimate in the preceding proof
requires only $p-1>2(d-1)$.
\end{proof}

In the range of Theorem~\ref{thm:u:linear-binomials}, the normalized valuation is $(k+r)/(p-1)$. It depends only on $p$ and $d$, even when the coefficients $A$ and $B$ generate the entire summation field.

\clearpage

\phantomsection

\bigskip
\noindent\begin{minipage}{\linewidth}
\small\raggedright
\textbf{Daqing Wan}\\[2pt]
Center for Discrete Mathematics and College of Mathematics and Statistics,\\
Chongqing University, Chongqing 401331, China.\\
\href{mailto:dwan@math.uci.edu}{dwan@math.uci.edu}
\end{minipage}

\end{document}